\documentclass[11pt,a4paper]{article}
\usepackage[margin=27mm]{geometry}
\usepackage{amsmath,amssymb,amsthm}
\usepackage[hidelinks]{hyperref}
\newtheorem{theorem}{Theorem}
\newtheorem{lemma}[theorem]{Lemma}
\title{Binary Optimality in an Integer Linear Programming Formulation of Three-Term Arithmetic Progression-Free Sets}
\author{Goutam Pal\\[3pt]
\small DB-28, Ashray Apartment, Sastry Bagan, Deshbandhu Nagar\\
\small Baguiati, Kolkata--700059, India\\
\small Email: \href{mailto:gkmstr@gmail.com}{gkmstr@gmail.com}\\
\small Telephone: +91 9883265656}
\date{}
\begin{document}
\maketitle
\begin{abstract}
We consider an integer linear programming formulation of the maximum cardinality of a subset of the first $n$ positive integers containing no three distinct terms in arithmetic progression. The binary restriction is relaxed to nonnegative integrality. We prove that for every $n\ge9$ every optimal solution of the resulting problem is binary, so that its optimal value is exactly the maximum cardinality of a three-term progression-free subset. The threshold is sharp. The proof uses forced zero coordinates, reduction in dimension and strong induction.
\end{abstract}
\noindent\textbf{Keywords:} Arithmetic progression-free sets; integer linear programming; binary optimality.\\
\textbf{MSC 2020:} 11B25, 90C10.
\section{Introduction}
Erd\H{o}s conjectured that every set $S$ of positive integers for which $\sum_{a\in S}1/a=\infty$ contains arithmetic progressions of arbitrary length. For a fixed integer $k\ge3$, let $\mathcal F_k$ be the family of subsets of positive integers containing no $k$ distinct terms in arithmetic progression. In earlier work \cite{pal1}, the author showed, assuming the corresponding case of Erd\H{o}s's conjecture, that there exists a member of $\mathcal F_k$ maximizing the reciprocal sum among all members of this family.

Gerver \cite{gerver} speculated that for each odd prime $p$ the greedy $p$-term progression-free sequence maximizes the reciprocal sum. Gerver and Ramsey \cite{ramsey} had given heuristic evidence against the analogous property for composite $p$. In \cite{pal2}, the author disproved Gerver's speculation for every odd prime $p$. More precisely, let $\alpha(0)=0$ and let $\alpha(j)$, for $j\ge1$, be the smallest integer greater than $\alpha(j-1)$ that can be adjoined without forming a $p$-term progression. There exists an increasing $p$-term progression-free sequence $\gamma$, starting at zero, such that for all sufficiently large $N$,
\[\sum_{j=0}^N\frac1{1+\alpha(j)}<\sum_{j=0}^N\frac1{1+\gamma(j)}.\]
The corresponding strict inequality also holds for the infinite sums. Rankin's construction of large progression-free sets \cite{rankin} was an essential ingredient in this investigation.

Write $[n]=\{1,\ldots,n\}$ and define the size function
\[A_k(n)=\max\{|S|:S\subseteq[n],\ S\in\mathcal F_k\}.\]
If $S(t)=|S\cap[\lfloor t\rfloor]|$ for $S\in\mathcal F_k$, partial summation gives
\[\sum_{\substack{a\in S\\a\le N}}\frac1a=\frac{S(N)}N+\int_1^N\frac{S(t)}{t^2}\,dt.\]
Since $S(t)\le A_k(\lfloor t\rfloor)$, a bound $A_k(N)\ll N/(\log N)^{1+\varepsilon}$ for some $\varepsilon>0$ would imply convergence of the reciprocal sum. Motivated by this connection and the problem of sharpening upper bounds for the size function, the author initiated the present approach during 2012--2013.

Since then Bloom and Sisask \cite{bloom} have established such a bound for $k=3$, settling the three-term case of Erd\H{o}s's conjecture. Kelley and Meka \cite{kelley} subsequently obtained substantially stronger bounds.

Gasarch, Glenn and Kruskal \cite{gasarch}, Section 7, formulated the maximum cardinality problem for three-term progression-free sets as a binary integer program and used its continuous linear programming relaxation to obtain upper bounds. In contrast, the present paper retains integrality while removing the individual upper bounds on the variables. The aim is to obtain structural information, particularly about forced zero coordinates, which in the binary setting identify integers excluded from the associated set. At the time of the original investigation, the computational data needed to explore this approach were not available to the author. We establish here an exact equivalence for three-term progressions, rather than a new asymptotic estimate.
\section{Formulation and main result}
For integers $n\ge k\ge3$, let $L_n^{(k)}$ be the problem of maximizing $\sum_{i=1}^n x_i$ subject to
\begin{equation}\sum_{j=0}^{k-1}x_{i+jd}\le k-1\qquad(i,d\ge1,\ i+(k-1)d\le n),\end{equation}
where the variables are nonnegative integers. Restriction to binary variables gives precisely the size function $A_k(n)$, since the support of a binary feasible vector is progression-free and conversely.

For $k=3$, write $Z(n)$ for the maximum objective value. Then $Z(n)\ge A_3(n)$. Every index belongs to a progression of length three because $n\ge3$ (indeed, consecutive triples suffice). Thus every feasible coordinate lies in $\{0,1,2\}$.
\begin{theorem}For every $n\ge9$, every optimal solution of $L_n^{(3)}$ is binary. In particular, $Z(n)=A_3(n)$. The threshold $n=9$ is sharp.\end{theorem}
\section{Preliminary lemmas}
\begin{lemma}Suppose a feasible solution of $L_n^{(3)}$, $n\ge3$, has $x_\ell=2$. Apart from the possibility that its total is 2, all potentially nonzero coordinates other than $x_\ell$ lie in a progression of common difference 2 having $q$ positions, where $q\le\lfloor(n+2)/4\rfloor$. If $q\le3$, the total is at most 4; if $q\ge3$, it is at most $2+Z(q)$.\end{lemma}
\begin{proof}Reflection preserves the constraints and objective, so assume $\ell\le(n+1)/2$. If $\ell=(n+1)/2$ for odd $n$, the triples $(j,\ell,n+1-j)$ for $j<\ell$ force every other coordinate to vanish. Otherwise $\ell\le n/2$.

For $1\le j<\ell$, the progression $(j,\ell,2\ell-j)$ forces $x_j=x_{2\ell-j}=0$. Hence all positions through $2\ell-1$, except $\ell$, vanish. Put $t=\lfloor(n+\ell)/2\rfloor$. For $2\ell\le j\le t$, the progression $(\ell,j,2j-\ell)$ forces $x_j=0$. Consequently,
\begin{equation}x_j=0\quad(1\le j\le t,\ j\ne\ell).\end{equation}
If $m>t$ and $m\equiv\ell\pmod2$, the progression $(\ell,(\ell+m)/2,m)$ forces $x_m=0$. The remaining possible positions therefore have parity opposite to $\ell$ and exceed $t$. List them as $a,a+2,\ldots,a+2(q-1)$. Since $t\ge\lfloor(n+1)/2\rfloor$,
\begin{equation}q\le\left\lceil\frac{n-t}{2}\right\rceil\le\left\lceil\frac{\lfloor n/2\rfloor}{2}\right\rceil=\left\lfloor\frac{n+2}{4}\right\rfloor.\end{equation}
For $q\ge3$ the coordinates at these positions form a feasible vector for $L_q^{(3)}$, by the affine correspondence of progressions. The total is therefore at most $2+Z(q)$.

For $q=0,1$ the remaining contribution is at most 2. For $q=3$ the three positions themselves form a progression and have total at most 2. If $q=2$, the first surviving position $a$ satisfies $1\le a-2\le t$ (here $t\ge2$), and $a-2\ne\ell$ by parity. By (2), $x_{a-2}=0$. Thus the progression $(a-2,a,a+2)$ bounds the remaining contribution by 2.
\end{proof}
\begin{lemma}For $3\le r\le8$, $Z(r)\le4$. In particular, $Z(8)=A_3(8)=4$.\end{lemma}
\begin{proof}A progression-free subset of $[8]$ of size at least five must, after reflection if necessary, contain at least three elements of $[4]$. The only possible triples there are $\{1,2,4\}$ and $\{1,3,4\}$; all four elements cannot occur. In the first case, 6 and 7 are forbidden by $(2,4,6)$ and $(1,4,7)$, and 5 and 8 cannot both occur by $(2,5,8)$. In the second case, 5 and 7 are forbidden by $(1,3,5)$ and $(1,4,7)$, and 6 and 8 cannot both occur by $(4,6,8)$. Either way at most one element of $[5,8]$ can occur, a contradiction. The set $\{1,2,4,8\}$ gives equality.

For $3\le r\le8$ a binary vector has total at most 4. A nonbinary vector contains a 2, and Lemma 2 applies with $q\le2$, giving the same bound. The binary example gives $Z(8)=4$.
\end{proof}
\begin{lemma}For every positive integer $q$, $A_3(3q)\ge2A_3(q)$.\end{lemma}
\begin{proof}Choose a progression-free $S\subseteq[q]$ of size $A_3(q)$. The set $S\cup(S+2q)$ is contained in $[3q]$. Neither copy contains a progression. If the first two terms of a progression lie in $[1,q]$, the third is at most $2q-1$; if the last two lie in $[2q+1,3q]$, the first is at least $q+2$. Thus no progression meets both copies. The union has size $2A_3(q)$.
\end{proof}
\section{Proof of Theorem 1}
The sets $\{1,2,4,8,9\}$ and $\{1,2,4,5,10,11,13\}$ are progression-free. Hence
\begin{equation}\label{base}A_3(n)\ge5\ (n\ge9),\qquad A_3(n)\ge7\ (n\ge13).\end{equation}
Proceed by strong induction on $n\ge9$. Assume the theorem in every dimension $9\le m<n$. Suppose an optimal vector has a coordinate equal to 2. The central-index case of Lemma 2 has total 2, contradicting \eqref{base}. Otherwise let $q\le\lfloor(n+2)/4\rfloor$ be as in that lemma.

\noindent\textit{Case 1: $q\le3$.} Lemma 2 gives $Z(n)\le4<A_3(n)$, a contradiction.

\noindent\textit{Case 2: $4\le q\le8$.} The bound on $q$ implies $n\ge14$. Lemmas 2 and 3 give $Z(n)\le2+Z(q)\le6<7\le A_3(n)$, again a contradiction.

\noindent\textit{Case 3: $q\ge9$.} Since $q<n$, the induction hypothesis gives $Z(q)=A_3(q)$. Also $3q\le3(n+2)/4\le n$. Using Lemma 4 and \eqref{base} gives
\[Z(n)\le2+Z(q)=2+A_3(q)<2A_3(q)\le A_3(n),\]
a contradiction. For $n=9$ only the first case (or the central-index case) is possible, so the induction is initialized. Every optimal coordinate is therefore binary, as asserted.

For sharpness, Lemma 3 gives $Z(8)=4$. The vector $(2,0,0,0,0,0,0,2)$ is feasible: no three-term progression in $[8]$ contains both endpoints, since their difference is odd and they would have to be the extreme terms. Its total is 4, so it is optimal but not binary. This completes the proof.
\section*{Concluding remarks}
The theorem shows that the nonnegative integer formulation preserves both the optimal value and the optimal vectors of the binary problem for $n\ge9$. It provides a basis for investigating the size function through the structure of the system of inequalities. No sharper asymptotic bound is claimed here.
\section*{Acknowledgements}
The author expresses his sincere gratitude to Mrs. Amrita De (Sen Majumder), Advocate, High Court, Calcutta, for her insistence that he return to the pursuit of mathematics. The author acknowledges the assistance of ChatGPT (OpenAI) in preparing, organizing and checking the manuscript, and takes responsibility for its mathematical content and conclusions.

\end{document}